\documentclass[a4paper]{amsart}
\usepackage{amssymb,amsmath,float,amsfonts,latexsym,amsthm,comment,pinlabel,comment,lineno,caption}

\numberwithin{equation}{section}

\usepackage[mathscr]{eucal}

\usepackage{float}
\usepackage[T1]{fontenc}
\usepackage{txfonts}
\usepackage[pdftex,bookmarks=true]{hyperref}
\usepackage{graphicx}
\usepackage{subfigure}
\usepackage{wrapfig}
\usepackage{import}
\usepackage{epsfig}
\usepackage{enumerate}
\usepackage[all]{xy}
\usepackage{booktabs}
\usepackage{xcolor}
\theoremstyle{plain}
\newtheorem{thm}[subsection]{Theorem}

\newtheorem{lemma}[subsection]{Lemma}

\theoremstyle{definition}

\newtheorem{rmk}[subsection]{Remark}

\numberwithin{equation}{section}

\author{Subash Chandra Behera}
\address{
School of Mathematics \& Computer Science\\
Indian Institute of Technology Goa\\
At Goa College of Engineering Campus\\
Farmagudi, Ponda-403401 \\
Goa, India}
\email{subashbehera0923@gmail.com}
\author{Shiv Parsad}
\address{
School of Mathematics \& Computer Science\\
Indian Institute of Technology Goa\\
At Goa College of Engineering Campus\\
Farmagudi, Ponda-403401 \\
Goa, India} 
\email{shiv@iitgoa.ac.in}
\begin{document}

\title{Deformation into the Thurston set}



\begin{abstract}
Let $S_g$ be a closed oriented surface of genus $g\geq 2$,
and let $\chi_g$ denote the Thurston set of hyperbolic
surfaces whose systolic geodesics fill the surface.
For infinitely many values of $g\ge41$, we construct a deformation
in $\mathcal{M}_g$ that starts outside $\chi_g$, enters it,
and subsequently leaves it. The systolic length strictly
increases until the deformation reaches $\chi_g$ and strictly
decreases thereafter.
\end{abstract}

\maketitle

%%%%%%%%%%%%%% Section 1 (Introduction) %%%%%%%%%%%%

\section{Introduction}

The study of systole-increasing deformations on hyperbolic surfaces traces back to Thurston's introduction of a spine for Teichmüller space \cite{Thu85}. Thurston considered the set $\chi_g$ of surfaces whose systolic geodesics fill the surface. For a surface not in $\chi_g$, Thurston introduced an idea of deformation to strictly increase its systolic length. Building upon this, Schmutz \cite{Sch93,SS99} and Akrout \cite{Akr03} systematically studied the systole function, with Akrout proving that it acts as a topological Morse function on Teichmüller space.

% Topological Morse functions are defined in \cite{Mor59}. In \cite{Irm25a}, Irmer gives a simple construction of continuous families of topological Morse functions. Furthermore, in \cite{Irm25b}, it is shown that the Thurston spine satisfies properties analogous to Morse-Smale complexes.

% The Bolza surface in genus 2 and the Klein Quartic are well-known examples of critical points of the systole function \cite{AII26}.

The collar theorem implies that the systole function does not attain a minimum on Teichmüller space for $g \ge 2$ \cite{PB}. In contrast, determining its global maximum remains open for $g > 2$. For $g=2$, Jenni established the bound $\cosh(\ell_\gamma(X)/2) \le \sqrt{2} + 1$ for all $X \in \mathcal{T}_2$, with equality uniquely realized by the Bolza surface \cite{Jen84}. Geometrically, the 12 systolic geodesics of the Bolza surface decompose it into hyperbolic triangles with interior angles $(\pi/4, \pi/4, \pi/4)$ \cite{Sch93}.

In relation to the size of filling sets, Anderson, Parlier, and Pettet established asymptotic bounds on the minimal cardinality of simple closed curves that fill a surface \cite{APP11}. They further demonstrated the geometric constraints of systoles by proving that the number of curves in a filling set of systoles must grow at a rate of at least $g/\log(g)$. Furthermore, they constructed hyperbolic surfaces of genus
$g$ having $2g+2$ systolic geodesics and showed that a
suitable choice of $2g$ of these geodesics strictly fills
the surface. In \cite{SANKI_2018}, Sanki introduces hyperbolic surfaces with exactly $2g$ systolic geodesics and remarks on systolic length increasing deformation in the moduli space. Furthermore, in \cite{FB22, Mat23} Fortier Bourque and Mathieu have investigated the dimension of the Thurston set $\chi_g$, while Fortier Bourque and Rafi established explicit sequences of closed hyperbolic surfaces that serve as local maxima for the systole function \cite{FBR22}.

Most recently, An, Ihringer, and Irmer \cite{AII26} investigated minimal filling subsets of systoles and their relation to the dimension of the Thurston spine. Furthermore, Dey, Saha, and Sanki constructed ``Bolza-like'' surfaces, whose systolic geodesics decompose the surface into $(p, q, r)$-triangles for infinitely many genera $g \ge 9$. Additionally, they introduced a deformation for hyperbolic surfaces within the Thurston set and showed that it strictly increases the systolic length \cite{DSS26}. Recently, Dey and Sanki studied strictly systole-increasing deformations of translation surfaces terminating at a maximal translation surface \cite{DS26}.

In this article, we investigate a systole-increasing deformation of hyperbolic surfaces 
that originates outside the Thurston set and subsequently
enters it. Thereafter, the systolic length strictly decreases,
and the surface no longer belongs to the Thurston set.

Although our technique is similar as in \cite{DSS26}, our construction
achieves a strictly larger systolic length. Constructing
surfaces with larger systolic lengths is crucial in extremal
geometry, as it provides closer approximations to unknown
global maxima \cite{FBR22,Sch93}. However, because our surface
has fewer than $6g-5$ systoles, it cannot be a maximal surface. While it is natural to inquire about the all  cases, they remain beyond the scope
of our current techniques.
In particular, we prove the following:

\begin{thm}\label{thm2}
Let $g=1+\frac{5mn}{4}$, where $m\geq 4$ and
$n\geq 8$ are even integers.
Then there exists a continuous function $$\mathcal{H}_g : \left(0, \frac{\pi}{8}\right] \to \mathcal{M}_g$$ satisfying the following conditions:
\begin{enumerate}[(i)]
\item  $\mathcal{H}_g(t) \notin \chi_g$, for $0<t<\pi/8$ and  $\mathcal{H}_g(\pi/8) \in \chi_g$.
    \item  $\mathrm{sys}(\mathcal{H}_g(t_1)) < \mathrm{sys}(\mathcal{H}_g(t_2))$ for all $0 < t_1 < t_2 \leq \frac{\pi}{8}$.
    \item  $\mathrm{sys}(\mathcal{H}_g(\pi/8))=4\cosh^{-1}\!\left(\frac{1}{\sqrt{2-\sqrt{2+\sqrt{2}}}}\right)$.
    \item  The number of systoles is given by
    \[
    |\mathrm{sys}(\mathcal{H}_g(t))| = \begin{cases} 
    \frac{2}{5}(4g-4) & \text{if } t \in (0, \frac{\pi}{8}), \\
     \frac{4}{5}(6g-6) & \text{if } t = \frac{\pi}{8}.
    \end{cases}
    \]
\end{enumerate}
\end{thm}

\begin{rmk}
The deformation constructed above extends to $t\in(0,\pi/4)$.
For $t\in(\pi/8,\pi/4)$, a similar construction applies, along which
the systole strictly decreases and the surfaces no longer belong to
the Thurston set.
\end{rmk}

\section{Preliminaries}
In this section, we state some basic hyperbolic trigonometry formulae.

\begin{lemma} \cite{PB} \label{sine and cosine rules}
Let $T$ be a hyperbolic triangle with angles
$\alpha,\beta,\gamma$ and opposite sides of lengths
$a,b,c$ (see Figure~\ref{Triangle}). Then

\vspace{1em}
\noindent
\begin{minipage}[c]{0.62\linewidth}
  \begin{enumerate}[(i)]
    \item $\displaystyle
    \frac{\sinh a}{\sin\alpha}
    =\frac{\sinh b}{\sin\beta}
    =\frac{\sinh c}{\sin\gamma},$
    \item $\cos\gamma=-\cos\alpha\cos\beta
    +\sin\alpha\sin\beta\cosh c,$
    \item $\cosh c=\cosh a\cosh b
    -\sinh a\sinh b\cos\gamma.$
  \end{enumerate}
\end{minipage}\hfill%
\begin{minipage}[c]{0.35\linewidth}
  \centering
  \includegraphics[width=0.75\linewidth]{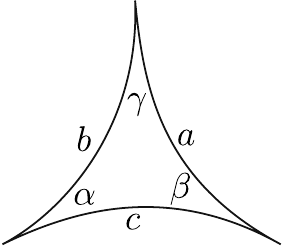}
  \captionsetup{hypcap=false,width=\linewidth}
  \captionof{figure}{A triangle}
  \label{Triangle}
\end{minipage}
\end{lemma}
Now we present hyperbolic trigonometry formulae for a right-angled hyperbolic triangle in the following lemma.
\begin{lemma}\label{Right Angled Trigonometry} \cite{PB}
Let $ABC$ be a hyperbolic triangle with side lengths $a, b, c$, where the side of length $a$ is opposite to angle $A$ and there is a right angle at $A$ (see Figure \ref{RightAngledTriangle}). Then, the following relations hold:

\noindent%
\begin{minipage}{0.5\textwidth}
\begin{enumerate}
\item[(i)]  $\cosh a=\cosh b \cosh c $,  
\item[(ii)]  $\cosh a= \cot B \cot C$,
\item[(iii)]  $\sinh b= \sin B \sinh a$,  
\item[(iv)]  $\sinh c=\cot B \tanh b$,  
\item[(v)]  $\cos C =\cosh c \sin B$,  
\item[(vi)]  $\cos B =\tanh c \coth a$.  
\end{enumerate}
\end{minipage}\hfill%
\begin{minipage}{0.45\textwidth}
\begin{figure}[H]
    \centering
    \includegraphics[width=0.6\linewidth]{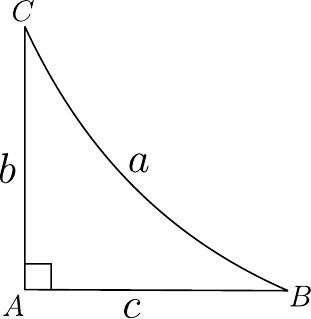}
    \caption{A right angled triangle}
    \label{RightAngledTriangle}
\end{figure}
\end{minipage}
\end{lemma}

\subsection{Riemann--Hurwitz formula}

We recall the Riemann--Hurwitz formula, referring the reader to
\cite{APS16, Har66} for a more detailed exposition.

Let $C_n=\langle\sigma\rangle$ act effectively and orientation-preservingly
on a closed hyperbolic surface $S_g$ of genus $g$, where $C_n$
denotes the cyclic group of order $n$. This action induces a branched
covering
\[
S_g\longrightarrow S_g/\langle\sigma\rangle
\]
of degree $n$. Suppose that the quotient orbifold has $\ell$ cone
points $x_1,\ldots,x_\ell$ with corresponding cone orders
$n_1,\ldots,n_\ell$. If the underlying quotient surface has genus
$g_0$, then the genus $g$ of $S_g$ is determined by the
Riemann--Hurwitz equation:
\begin{equation}\label{eq:riemann-hurwitz}
\frac{2-2g}{n}
=
2-2g_0+\sum_{j=1}^{\ell}
\left(\frac{1}{n_j}-1\right).
\end{equation}

\section{The quadrilateral and its geometric properties}

In this section, we construct a hyperbolic quadrilateral by
gluing two isometric copies of a hyperbolic triangle. In the
following lemma, we establish the uniqueness of the
quadrilateral up to isometry and show that its diagonals
and the common perpendiculars of its opposite sides have
the same midpoint. These geometric properties will be used
in the construction of our deformation.

\begin{lemma}\label{Q1}
    \begin{enumerate}[(i)]
        
   \item Let $\alpha$, $\beta$, and $\gamma$ be positive real numbers such that $\alpha+\beta+\gamma<\pi$. Then there exists a unique hyperbolic quadrilateral $ABCD$ (with vertices in cyclic order) satisfying
\(
\angle BAC = \angle ACD = \alpha, \angle ACB = \angle CAD = \beta, \text{ and } \angle ABC=\angle ADC=\gamma.
\)
\item Let $O$ be the intersection point of the diagonals $AC$ and $BD$. The common perpendiculars of opposite sides pass through $O$, and both the diagonals and the common perpendiculars bisect each other at this point.

\end{enumerate}
\end{lemma}

\begin{proof}
    \noindent \textit{Proof of (i):} For $\alpha+\beta+\gamma<\pi$, there exists a unique hyperbolic triangle with angles $\alpha$, $\beta$, and $\gamma$ \cite{AFB}. Attach two isometric copies of such a triangle to construct the required quadrilateral $ABCD$.
    
    \begin{figure}[H]
        \centering
        \includegraphics[width=0.8\linewidth]{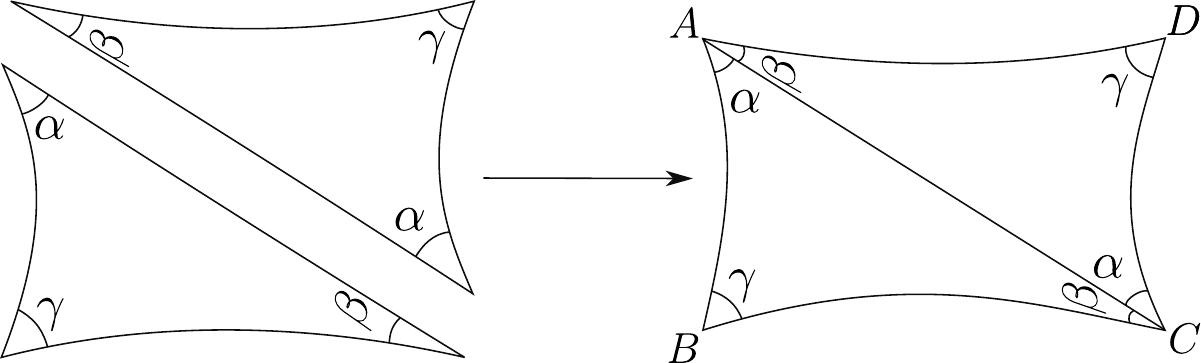}
        \caption{Gluing two isometric copies of the triangle.}
        \label{fig:placeholder}
    \end{figure}

    \noindent \textit{Proof of (ii):} Let $O$ be the intersection of the diagonals $AC$ and $BD$. 
    
    \begin{figure}[H]
        \centering
        \includegraphics[width=0.4\linewidth]{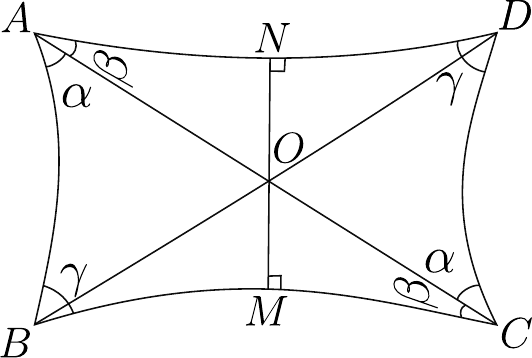}
        \caption{The constructed quadrilateral and its diagonals.}
        \label{ABCD_1}
    \end{figure}

    By construction, $AB = CD$ and $BC = AD$, which implies $\triangle ABD \cong \triangle CDB$. Consequently, $\triangle AOB \cong \triangle COD$ (since $AB=CD$, $\angle BAO = \angle DCO = \alpha$, and vertically opposite angles at $O$ are equal). Thus, $OA=OC$ and $OB=OD$, proving that the diagonals bisect each other at $O$.

    Let $N$ and $M$ be the feet of the perpendiculars from $O$ to $AB$ and $CD$, respectively. The right-angled triangles $\triangle AON$ and $\triangle COM$ are congruent by Lemma \ref{Right Angled Trigonometry} (iii) (since $OA = OC$ and $\angle NAO = \angle MCO = \alpha$). This implies $ON = OM$ and $\angle AON = \angle COM$. Because $AC$ is a straight geodesic, $\angle AON = \angle COM$ implies that $M, O,$ and $N$ are strictly collinear. Thus, $MN$ is a single continuous geodesic segment that is the unique common perpendicular to $AB$ and $CD$, passing through $O$ and bisecting it. The same argument applies to the opposite sides $AD$ and $BC$, completing the proof.
\end{proof}
The following lemma identifies the shortest segment in the quadrilateral and establishes its strict monotonicity, which will be used to determine the systole of the deformed surface.

\section{Deformation for surfaces}
The following lemma establishes strict inequalities between the side lengths and common perpendiculars of a quadrilateral, allowing us to identify the systole:

\begin{lemma}\label{Q2}
Let $Q_\epsilon$ be the quadrilateral $ABCD$ with $\alpha=\frac{3\pi}{16}-\frac{\epsilon}{2}$, $\beta=\frac{\pi}{16}+\frac{\epsilon}{2}$, and $\gamma=\pi/8$.
\begin{enumerate}[(i)]
\item Let $x_\epsilon$ denote the common length of the
opposite sides $AB$ and $CD$, $\ell_\epsilon$ the length
of the diagonal $AC$, and $r_\epsilon$ the common length
of the opposite sides $BC$ and $AD$. Then
\[
x_\epsilon \leq \ell_\epsilon \leq r_\epsilon,
\]
with equality throughout if and only if
$\epsilon=\frac{\pi}{8}$.

\item  The side length $x_\epsilon$ is strictly increasing on $(0, \frac{\pi}{8}]$.

\item  Let $p_\epsilon$ and $q_\epsilon$ denote the lengths of the common perpendiculars between $AD$ and $BC$, and between $AB$ and $CD$, respectively. Then $x_\epsilon < 4p_\epsilon$ and $x_\epsilon < 2q_\epsilon$.

\end{enumerate}
\end{lemma}

\begin{proof}
[Proof of (i).] By Lemma \ref{sine and cosine rules} applied to $\triangle ABC$, we have 
$$\frac{\sinh x_\epsilon}{\sin\left(\frac{\pi}{16}+\frac{\epsilon}{2}\right)} = \frac{\sinh \ell_\epsilon}{\sin\left(\frac{\pi}{8}\right)} = \frac{\sinh r_\epsilon}{\sin\left(\frac{3\pi}{16}-\frac{\epsilon}{2}\right)}.$$
For $\epsilon \in (0, \frac{\pi}{8}]$, the angles satisfy $\frac{\pi}{16}+\frac{\epsilon}{2} \leq \frac{\pi}{8} \leq \frac{3\pi}{16}-\frac{\epsilon}{2}$. Because $\sinh$ is strictly increasing for positive arguments, it follows that $x_\epsilon \leq \ell_\epsilon \leq r_\epsilon$. Equality holds if and only if $\frac{\pi}{16}+\frac{\epsilon}{2} = \frac{\pi}{8} = \frac{3\pi}{16}-\frac{\epsilon}{2}$, which occurs exactly at $\epsilon = \frac{\pi}{8}$.

\textit{Proof of (ii).} By Lemma \ref{sine and cosine rules}, we obtain
$$\cosh x_\epsilon = \frac{\cos\left(\frac{\pi}{16} + \frac{\epsilon}{2}\right) + \cos\left(\frac{\pi}{8}\right)\cos\left(\frac{3\pi}{16} - \frac{\epsilon}{2}\right)}{\sin\left(\frac{\pi}{8}\right)\sin\left(\frac{3\pi}{16} - \frac{\epsilon}{2}\right)}.$$
Using the identity $\cos\left(\frac{\pi}{16} + \frac{\epsilon}{2}\right) = \cos\left(\frac{\pi}{4} - \left(\frac{3\pi}{16} - \frac{\epsilon}{2}\right)\right) = \frac{1}{\sqrt{2}}\left[ \cos\left(\frac{3\pi}{16} - \frac{\epsilon}{2}\right) + \sin\left(\frac{3\pi}{16} - \frac{\epsilon}{2}\right) \right]$, we get
$$\cosh x_\epsilon = \left( \frac{1}{\sqrt{2}\sin\left(\frac{\pi}{8}\right)} + \cot\left(\frac{\pi}{8}\right) \right) \cot\left(\frac{3\pi}{16} - \frac{\epsilon}{2}\right) + \frac{1}{\sqrt{2}\sin\left(\frac{\pi}{8}\right)}.$$
Taking the derivative with respect to $\epsilon$, we obtain
$$\frac{d}{d\epsilon}(\cosh x_\epsilon) = \frac{1}{2} \left( \frac{1}{\sqrt{2}\sin\left(\frac{\pi}{8}\right)} + \cot\left(\frac{\pi}{8}\right) \right) \csc^2\left(\frac{3\pi}{16} - \frac{\epsilon}{2}\right).$$
Since all constant coefficients are strictly positive and $\csc^2(\theta) > 0$, the derivative is strictly positive. Thus, $\cosh x_\epsilon$ and $x_\epsilon$ are strictly increasing on $(0, \frac{\pi}{8}]$.

\textit{Proof of (iii).} The length $p_\epsilon$ satisfies
$$\sinh^2\left(\frac{p_\epsilon}{2}\right) = \frac{\cos\left(\frac{\pi}{8}\right) + \cos\left(\frac{\pi}{4}\right)}{2} \cdot \frac{\sin\left(\frac{\pi}{16} + \frac{\epsilon}{2}\right)}{\sin\left(\frac{3\pi}{16} - \frac{\epsilon}{2}\right)}.$$
As $\epsilon$ increases, the numerator strictly increases and the denominator strictly decreases, so $p_\epsilon$ strictly increases. The absolute maximum of $x_\epsilon$ occurs at $\epsilon = \frac{\pi}{8}$:
$$\max(\cosh x_\epsilon) = \frac{\cos\left(\frac{\pi}{8}\right)}{1 - \cos\left(\frac{\pi}{8}\right)} \approx 12.137 < 14.$$
The absolute minimum of $p_\epsilon$ occurs as $\epsilon \to 0$:
$$\min\left(\sinh^2\frac{p_\epsilon}{2}\right) \to \frac{\cos\left(\frac{\pi}{8}\right) + \cos\left(\frac{\pi}{4}\right)}{2} \frac{\sin\left(\frac{\pi}{16}\right)}{\sin\left(\frac{3\pi}{16}\right)} \approx 0.286.$$
Using $\cosh p_\epsilon = 1 + 2\sinh^2\left(\frac{p_\epsilon}{2}\right)$ and $\cosh 2\theta = 2\cosh^2\theta - 1$, this minimum evaluates to $\cosh p_\epsilon > 1.57$, $\cosh 2p_\epsilon > 3.93$, and $\cosh 4p_\epsilon > 29$. Since $\cosh x_\epsilon < 14 < 29 < \cosh 4p_\epsilon$, we strictly have $x_\epsilon < 4p_\epsilon$.

The length $q_\epsilon$ satisfies
$$\sinh^2\left(\frac{q_\epsilon}{2}\right) = \frac{\cos\left(\frac{\pi}{8}\right) + \cos\left(\frac{\pi}{4}\right)}{2} \cdot \frac{\sin\left(\frac{3\pi}{16} - \frac{\epsilon}{2}\right)}{\sin\left(\frac{\pi}{16} + \frac{\epsilon}{2}\right)}.$$
Because the sine ratio is inverted compared to $p_\epsilon$, $q_\epsilon$ is strictly decreasing. Since $x_\epsilon$ strictly increases and $q_\epsilon$ strictly decreases, the ratio $x_\epsilon/q_\epsilon$ strictly increases, reaching its absolute maximum at $\epsilon = \frac{\pi}{8}.$
We compute and obtain
$$x_{\pi/8} = \cosh^{-1}(12.137) \approx 3.188$$
$$\text{ and } q_{\pi/8} = 2 \sinh^{-1}\left(\sqrt{ \frac{\cos(\pi/8) + \cos(\pi/4)}{2} }\right) \approx 1.622.$$
The maximum ratio is $\frac{3.188}{1.622} \approx 1.965$. Because $1.965 < 2$, it universally holds that $x_\epsilon < 2q_\epsilon$. 
\end{proof}

Now, we are ready to prove Theorem \ref{thm2}.
\begin{proof}[Proof of Theorem \ref{thm2}]
Let $m \geq 4$ and $n \geq 8$. We construct a hyperbolic torus with $mn/2$ cone points of angle $\pi/2$ and $mn/2$ cone points of angle $\pi$, which is equivalent to having $mn/2$ cone points of order $4$ and $mn/2$ cone points of order $2$. Take $mn$ isometric copies of $Q_\epsilon$ and attach them by successive reflections to the right, downward, and to the left, forming a larger polygon $F_\epsilon$ (see \ref{grid1}) . By identifying opposite sides of $F_\epsilon$ in the usual way, we obtain a torus $T_\epsilon$ with $mn$ cone points.

\begin{figure}[H]
    \centering
    \includegraphics[width=0.95\linewidth]{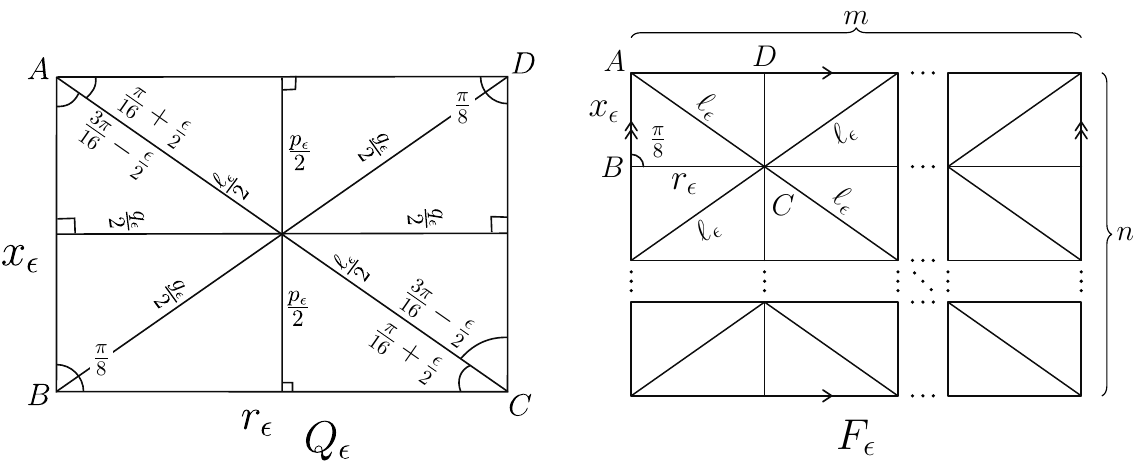}
    \caption{Reflecting $Q_\epsilon$ successively to get $F_\epsilon$.}
    \label{grid1}
\end{figure}

There exists a hyperbolic surface $S_g(\epsilon)$ of genus $g$
together with an orientation-preserving $C_4$-action generated by
\[
\sigma_\epsilon : S_g(\epsilon) \to S_g(\epsilon).
\]
The map $\sigma_\epsilon$ has exactly $mn/2$ fixed points,
and the involution $\sigma_\epsilon^2$ has exactly $3mn/2$
fixed points. Moreover, the quotient surface satisfies
\[
S_g(\epsilon)/\langle\sigma_\epsilon\rangle \cong T_\epsilon.
\]
Applying the Riemann-Hurwitz equation \eqref{eq:riemann-hurwitz}, we have
$$ \frac{2-2g}{4} = 2 - 2(1) + \frac{mn}{2} \left( \frac{1}{4} - 1 \right) + \frac{mn}{2} \left( \frac{1}{2} - 1 \right). $$
Simplifying this expression, we get $g = (4+5mn)/4$.

Following an argument similar to that of Dey, Saha, and Sanki (\cite{DSS26}, proof of Theorem 1.3), we consider a systolic geodesic \(\gamma\) on \(S_g(\epsilon)\). If \(\gamma\) passes through a fixed point of the involution \(\sigma_\epsilon^2\), then it passes through another fixed point diametrically opposite to the first one. Hence, \(\ell(\gamma)\geq 2x_\epsilon\). Otherwise, \(\gamma\) projects onto a closed geodesic, possibly non-simple, in \(T_\epsilon\) that does not pass through any of the cone points. Since \(m\geq4\) and \(n\geq8\), we observe from Lemma \ref{Q2}(iii) that
\[
\min\{np_\epsilon,mq_\epsilon\}>2x_\epsilon.
\]
Together with the length estimate for the remaining projections, this rules out the latter possibility. Consequently,
\[
\mathrm{sys}(S_g(\epsilon))
=\min\{2x_\epsilon,2\ell_\epsilon,2r_\epsilon\}.
\]

\noindent\textit{Proof of (i).}
For $0<\epsilon<\pi/8$, we have
$x_\epsilon<\ell_\epsilon<r_\epsilon$ by Lemma  \ref{Q2}(i).
Thus, $\mathrm{sys}(S_g(\epsilon))=2x_\epsilon$, and the
systolic geodesics are precisely the lifts of the sides of
length $x_\epsilon$. Cutting $S_g(\epsilon)$ along these
systolic geodesics gives a disjoint union of annuli.
Thus, the systolic geodesics do not fill $S_g(\epsilon)$,
and hence $\mathcal{H}_g(\epsilon)\notin\chi_g$.

At $\epsilon=\pi/8$, we have
$x_\epsilon=\ell_\epsilon=r_\epsilon$.
Thus,
\[
\mathrm{sys}(S_g(\pi/8))
=2x_{\pi/8}=2\ell_{\pi/8}=2r_{\pi/8}.
\]
Consequently, all the sides and the diagonals of type $AC$
lift to systolic geodesics. These systolic geodesics form
a triangulation of $S_g(\pi/8)$. Thus, the systolic
geodesics fill $S_g(\pi/8)$, and hence
$\mathcal{H}_g(\pi/8)\in\chi_g$.

\textit{Proof of (ii).}
By part (i), the systolic length of $S_g(\epsilon)$ is
$2x_\epsilon$. By Lemma~\ref{Q2}(ii), the function
$x_\epsilon$ is strictly increasing on $(0,\pi/8]$.
Hence, $\mathrm{sys}(\mathcal{H}_g(\epsilon))$ is strictly
increasing on $(0,\pi/8]$.

\textit{Proof of (iii).}  
Substituting $\epsilon = \pi/8$ into the expression for $x_\epsilon$ from Lemma \ref{Q2}, we get
$$2x_{\pi/8} = 4\cosh^{-1}\!\left(\frac{1}{\sqrt{2-\sqrt{2+\sqrt{2}}}}\right).$$

% $2x_{\pi/8}=2\cosh^{-1}\left( 3 + 2\sqrt{2} + (1+\sqrt{2})\sqrt{4+2\sqrt{2}} \right).$

\textit{Proof of (iv).}
For $\epsilon\in(0,\pi/8)$, there are $mn$ sides of
length $x_\epsilon$ on $T_\epsilon$, each of which lifts
to two systoles on $S_g(\epsilon)$. Thus, there are
$2mn$ systoles, which is equal to $\frac{2}{5}(4g-4)$.

At $\epsilon=\pi/8$, we have
$x_\epsilon=\ell_\epsilon=r_\epsilon$.
There are $mn$ sides of type $AB$, $mn$ sides of type
$BC$, and $mn$ diagonals of type $AC$. Each of these
segments lifts to two systoles. Thus, the total number
of systoles is $6mn$, which is equal to
$\frac{4}{5}(6g-6)$.
\end{proof}

\section*{Acknowledgements} 

The first author would like to thank the Council of Scientific
and Industrial Research (File No.~09/1290(0005)2020-EMR-I)
for providing financial support. The second author gratefully
acknowledges the financial support from the Science and
Engineering Research Board (SERB), Government of India,
through the MATRICS grant (File No.~MTR/2021/000067).

The authors also acknowledge the use of artificial intelligence
(AI) tools for checking the calculations and grammar in the
manuscript.

\bibliographystyle{plain}
\bibliography{Bibilography}

\end{document}